\documentclass[11pt,a4paper]{amsart}
\usepackage[T1]{fontenc}
\usepackage[utf8]{inputenc}
\usepackage{lmodern,microtype,amsmath,amssymb,amsthm,booktabs,array}
\usepackage[hmargin=2.5cm,vmargin=2.15cm]{geometry}
\usepackage[hidelinks]{hyperref}
\hypersetup{pdftitle={Picard groups of marked and unordered configurations on the projective line in arbitrary characteristic: After a table of Grothendieck},pdfauthor={Michel Planat}}
\theoremstyle{plain}
\newtheorem{theorem}{Theorem}
\newtheorem{proposition}[theorem]{Proposition}
\newtheorem{lemma}[theorem]{Lemma}
\newtheorem{corollary}[theorem]{Corollary}
\theoremstyle{remark}
\newtheorem{remark}[theorem]{Remark}
\newcommand{\Pic}{\operatorname{Pic}}
\newcommand{\Hom}{\operatorname{Hom}}
\newcommand{\Gm}{\mathbb G_m}
\newcommand{\Ga}{\mathbb G_a}
\newcommand{\PP}{\mathbb P}
\newcommand{\A}{\mathbb A}
\newcommand{\Z}{\mathbb Z}
\newcommand{\C}{\mathbb C}
\newcommand{\Sn}{\mathfrak S}
\newcommand{\Aff}{\mathrm{Aff}}
\newcommand{\disc}{\operatorname{disc}}
\newcommand{\divi}{\operatorname{div}}
\newcommand{\GL}{\mathrm{GL}}
\newcommand{\PGL}{\mathrm{PGL}}
\newcommand{\OX}{\mathcal O}
\newcommand{\X}{\mathcal X}
\newcommand{\Y}{\mathcal Y}
\title[Picard groups of configurations in arbitrary characteristic]{Picard groups of marked and unordered configurations on the projective line in arbitrary characteristic\\[3pt]\normalfont\large After a table of Grothendieck}
\author{Michel Planat}
\address{Universit\'e Marie et Louis Pasteur, Institut FEMTO-ST CNRS, 25000 Besan\c con, France}
\email{michel.planat@femto-st.fr}
\date{9 December 2026}
\begin{document}
\begin{abstract}
Let $S$ be a noetherian regular integral scheme and $n\geq3$. We compute the Picard groups of the stacks $\X_n=[M_{0,n,S}/\Sn_{n-1}]$ and $\Y_n=[M_{0,n,S}/\Sn_n]$ of configurations of points on a projective line, with one distinguished point and with no distinguished point, respectively. They are the direct sums of $\Pic(S)$ and cyclic groups of orders $(n-1)(n-2)/e$ and $(n-1)\gcd(2,n)/e$, where $e=2$ if $S$ has characteristic two and $e=1$ otherwise, including mixed characteristic. The distinguished tangent line generates the relative Picard group of $\X_n$; we identify the pullback from $\Y_n$ and the order of the tensor product of all tangent lines. The computation uses the reduced discriminant and the classical symmetry of the Vandermonde in characteristic two. No centring of roots or division by $n-1$ is needed. The resulting formulas give, in particular, a proof of the four-point assertion recorded in Grothendieck's Montpellier notes. Over $\C$, Kummer theory identifies these Picard groups with the character groups of the corresponding sphere mapping class groups. At four points the three-primary part also admits a description as the fixed subgroup of a rotation on the hexagonal torus.
\end{abstract}
\maketitle

\section{Introduction}

The Montpellier papers of Alexander Grothendieck contain a table of the orders of certain tangent line bundles on moduli spaces of punctured spheres. As transcribed in Michel Hua's modernised readings \cite{UM,HuaReg}, page 70 of folder 146, \emph{Groupo\"ides de Teichm\"uller}, asks for the least powers of the tangent line $L_n$ at the distinguished point and of the tensor product $L=L_1\otimes\cdots\otimes L_n$ that are equivariantly trivial, for $n=4,5,6$. Four of its six entries are marked with question marks. Folder 140-1, p.~22, contains a related assertion about equivariant $\Gm$-torsors on the thrice-punctured projective line with its anharmonic action: the group has order six, or three in characteristic two, over an appropriate regular integral base with trivial Picard group. The two questions meet at $M_{0,4}$, identified by the cross-ratio with the thrice-punctured line.

For the broader archival context, see Hua's recent study \cite[Sections~3.1 and~6.4]{HuaHist}, which distinguishes transcription from modern mathematical interpretation and traces the prominence of the thrice-punctured projective line in Grothendieck's work around 1980--1981. We use the modernised readings to locate the questions; the mathematical results below have independent proofs.

Hua \cite{HuaTan} gives the general characteristic-zero orders: $(n-1)(n-2)$ for the distinguished tangent line in the quotient by $\Sn_{n-1}$, and $n-1$ for $L$ in the quotient by $\Sn_n$. His argument uses monic polynomials modulo affine transformations, followed by centring the roots. His Remark 3 also computes the full Picard group of the unordered quotient in characteristic zero. The orders of both groups were already known topologically as the orders of the abelianisations of the corresponding sphere mapping class groups \cite{BB,FM}. In algebraic geometry, for even $n=2g+2\geq6$, the unordered Picard group occurs in Gorchinskiy and Viviani \cite{GV}, following the quotient-stack methods of Arsie and Vistoli \cite{AV}; Edidin and Hu \cite[Theorems 1.2--1.3]{EH}, building in the pointed setting on Pernice \cite{Per}, obtain integral Chow rings which give both Picard groups under their characteristic hypotheses. In particular, Edidin and Hu work over an algebraically closed field of characteristic not dividing $2g+2$. At $n=4$, the order six also follows over fields of characteristic different from two from the $\mu_2$-gerbe relating elliptic curves to configurations of four branch points with one distinguished, and the computation of $\Pic(\mathcal M_{1,1})$ by Mumford and Fulton--Olsson \cite{Mum,FO}. These comparisons do not give the characteristic-two formulas below. Hua explicitly leaves the characteristic-two and noninvertible-two cases of the four-point assertion untreated.

The discriminant calculation uses a classical fact explicitly recorded by Bertin \cite[Section 3.2, footnote 7 in the preprint]{Ber}: in characteristic two the Vandermonde is symmetric and irreducible in the symmetric polynomial ring, and the discriminant is its square. We apply this fact to the reduced discriminant divisor of configuration spaces, retaining the affine group rather than centring the roots. Related computations for pointed cyclic-cover stacks are due to Landi \cite{Lan}, using quotient presentations, units and characters; his Theorem 1.1 assumes a covering degree $r\geq2$ and characteristic not dividing $2rd$ (in his notation), and therefore does not address these configuration stacks or characteristic two. Our contribution is the characteristic-uniform calculation for both configuration stacks over regular integral bases, together with explicit generators and the forgetful pullback, rather than the discriminant identity itself.

Throughout, $S$ is a noetherian regular integral scheme, $K$ its function field, $R=\Gamma(S,\OX_S)$, and $n\geq3$. We write
\[
 \X_n=[M_{0,n,S}/\Sn_{n-1}],\qquad
 \Y_n=[M_{0,n,S}/\Sn_n],\qquad p:\X_n\longrightarrow\Y_n.
\]
Here $\Sn_{n-1}$ fixes the last point. The bundles $L_n$ and $L$ have their natural linearisations on $\X_n$ and $\Y_n$, respectively; we use additive notation for classes and also write $L$ for its pullback. Put
\[
 e=\begin{cases}1&\text{if }\operatorname{char}K\ne2,\\2&\text{if }\operatorname{char}K=2,\end{cases}
 \qquad d=\gcd(2,n),\qquad N=\frac{(n-1)(n-2)}{e},\qquad M=\frac{(n-1)d}{e}.
\]
Thus $e=2$ exactly when $2=0$ in $R$; the case $e=1$ includes mixed characteristic. Both $N$ and $M$ are integers.

\begin{theorem}\label{main}
There are isomorphisms
\[
 \Pic(\X_n)=\Pic(S)\oplus\Z/N,\qquad
 \Pic(\Y_n)=\Pic(S)\oplus\Z/M.
\]
The first cyclic summand is generated by the distinguished tangent class $[L_n]$. For the second there is a generator $J_n$, specified by a character of the binary-form group in Section~\ref{sec:unordered}, such that
\[
 p^*J_n=-\frac{n-2}{d}[L_n],\qquad [L]=dJ_n\quad\text{on }\Y_n.
\]
In particular $p^*$ is injective. The order of $[L]$ on either stack is
\[
 \begin{cases}
 n-1,&e=1,\\
 n-1,&e=2,\ n\text{ even},\\
 (n-1)/2,&e=2,\ n\text{ odd}.
 \end{cases}
\]
The base summands in these decompositions are the pullbacks of $\Pic(S)$.
\end{theorem}

\begin{corollary}\label{sign}
The line bundle associated with the sign character of the ordering torsor generates the unique subgroup of order two of the cyclic summand of each Picard group when $e=1$. It is trivial when $e=2$.
\end{corollary}

We have not found the uniform characteristic-two Picard group formulas for these configuration stacks with $n\geq5$ in the preceding literature; the marked four-point answer is already recorded in the archive and receives a proof here. We make no novelty claim for $n=3$ or for the known characteristic-zero orders. In particular, the purpose is not to rediscover the topological abelianisations but to establish the algebraic formulas over regular bases, identify the geometric generators, and explain precisely why characteristic two behaves differently.

Sections~\ref{sec:roots}--\ref{sec:marked} treat the affine slice and the Vandermonde; Section~\ref{sec:unordered} establishes the unordered result and the forgetful pullback. Section~\ref{sec:checks} returns to Grothendieck's table and checks the four- and five-point cases directly. Sections~\ref{sec:top}--\ref{sec:hol} give the complex character-group comparison and the cohomological interpretation on a holonomy torus.

\section{The affine slice and the Vandermonde}\label{sec:roots}
Put $m=n-1$. Denote by $F_j(Z)$ the ordered configuration scheme of $j$ distinct points of an $S$-scheme $Z$, and set $V_m=F_m(\A^1_S)$. Let $U_m\subset\A^m_S$ be the open of monic polynomials $f=x^m+c_1x^{m-1}+\cdots+c_m$ with invertible discriminant. The affine group $\Aff=\Ga\rtimes\Gm$ is written as pairs $(a,b)$ acting by $x\mapsto ax+b$, with $a$ invertible.

\begin{lemma}\label{slice}
Over any base there is an equivalence of stacks $\X_n\simeq[U_m/\Aff]$.
\end{lemma}
\begin{proof}
The action of $\PGL_2$ on $\PP^1_S$ is fppf-transitive, with stabiliser of $\infty$ equal to $\Aff$. The projection to the last point gives the induced scheme
\[
 F_n(\PP^1_S)\simeq\PGL_2\times^{\Aff}V_m.
\]
Taking quotient stacks yields $M_{0,n,S}\simeq[V_m/\Aff]$: the ordered triple of distinct sections trivialises the projective line, so the ordered quotient is the usual moduli scheme. These identifications commute with the action of $\Sn_m$. The map $V_m\to U_m$ sends the ordered roots to their polynomial; it is the finite \'etale $\Sn_m$-torsor of orderings of the finite \'etale root divisor. Consequently
\[
 \X_n\simeq[V_m/(\Aff\times\Sn_m)]\simeq[U_m/\Aff].
\]
No assumption on the invertibility of $m!$ is involved.
\end{proof}

Write $D_m=\prod_{i<j}(r_i-r_j)$ for the Vandermonde on $V_m$ and $q_m=\binom m2$. It has affine weight $q_m$ and transforms under $\Sn_m$ by the sign character.

\begin{lemma}\label{vand}
The complement of $U_m$ in $\A^m_S$ has a single irreducible reduced divisor $\Delta_m$. It is principal, with an equation $g_m$ satisfying
\[
 g_m=\begin{cases}\disc(f),&e=1,\\D_m\text{ expressed in the }c_i,&e=2,\end{cases}
 \qquad \disc(f)=g_m^e.
\]
The affine weight of $g_m$ is $2q_m/e$. Moreover
\[
 \Pic(U_m)\simeq\Pic(S),\qquad
 \Gamma(U_m,\OX^\times)=R^\times g_m^{\Z}.
\]
\end{lemma}
\begin{proof}
We use the convention $\disc(f)=D_m^2$. Over a field of characteristic two, $D_m$ is symmetric in the roots and hence a polynomial in the elementary symmetric functions, as noted by Bertin \cite[Section 3.2]{Ber}. In fact this holds over any ring of characteristic two, by the fundamental theorem of symmetric polynomials over $\mathbb F_2$ followed by base change. Thus $g_m$ is defined globally in both cases.

Over $K$, the substitution of elementary symmetric functions identifies the coefficient polynomial ring with the symmetric subring of $K[r_1,\ldots,r_m]$. In this latter polynomial ring, the distinct linear factors $r_i-r_j$ are prime. Any factor of $D_m^2$ in the symmetric subring must have equal multiplicity on all unordered pairs, since $\Sn_m$ acts transitively on them. If $e=1$, multiplicity one is excluded by a transposition, which sends $D_m$ to $-D_m\ne D_m$. The only multiplicities are zero and two. Thus $\disc(f)$ is irreducible in the coefficient ring. If $e=2$, the same argument applied to $D_m$ proves its irreducibility there. This also proves the corresponding statements over any field in the indicated characteristic.

There are no vertical codimension-one components of the zero locus: over every geometric point of $S$ there exist $m$ distinct roots, and $g_m$ does not vanish identically on the affine-space fibre. The support of the discriminant is irreducible, being the image on underlying points of $(r,h)\mapsto(x-r)^2h(x)$ from $\A^1_S\times_S\A^{m-2}_S$ (the existence of the factorisation is checked over geometric points). The generic-field calculation therefore gives $\divi(g_m)=\Delta_m$ on the regular total space. Notice that in mixed characteristic the reduced divisor on the total space can have a nonreduced special fibre. No assertion about a nowhere-vanishing relative differential is needed.

Homotopy invariance gives $\Pic(\A^m_S)=\Pic(S)$. In this setting it can also be seen directly: a divisor class on affine space restricts trivially to the generic affine-space fibre, so subtracting a principal divisor leaves a sum of vertical prime divisors. Each is the pullback of a codimension-one prime divisor of $S$, because the fibres of affine space are integral and have constant dimension. Regularity makes these divisors Cartier, and the zero section gives injectivity of pullback. The divisor localisation sequence, using $\divi(g_m)=\Delta_m$, gives both claimed formulas. Indeed the boundary map sends the generator of $\Z[\Delta_m]$ to zero in the ambient class group, and $\Gamma(\A^m_S,\OX^\times)=R^\times$. Finally the root differences are multiplied by $a$ under $(a,b)$, so the weight of $g_m$ is $2q_m/e$.
\end{proof}

\begin{remark}[Descent of units]\label{unitdesc}
The same mechanism can be expressed entirely on the ordered configuration scheme. Localisation on $\A^m_S$ along the distinct diagonals gives
\[
 \Gamma(V_m,\OX^\times)=R^\times\prod_{i<j}(r_i-r_j)^{\Z}.
\]
The exponents are unique, since each factor cuts out its own prime divisor; all diagonals are principal. A permutation-invariant unit has constant exponent on all pairs, so is $uD_m^k$ with $u\in R^\times$. The sign of a transposition forces $k$ to be even if $e=1$ and imposes no condition if $e=2$. Descent along the finite \'etale ordering torsor recovers exactly the units in Lemma~\ref{vand}, without using linear reductivity or dividing by a group order. This also explains why the halving depends on the characteristic of the total integral base, not on the presence of a characteristic-two fibre.
\end{remark}

\section{Linearisations and the distinguished point}\label{sec:marked}
We record only the unit factorisations needed for the two groups used here. If $Z$ is a regular integral noetherian $S$-scheme, then
\begin{align}
 \Gamma(\Aff\times_S Z,\OX^\times)&=\Gamma(Z,\OX^\times)a^{\Z},\label{affunits}\\
 \Gamma((\GL_2\times\Gm)\times_S Z,\OX^\times)&=\Gamma(Z,\OX^\times)\det^{\Z}s^{\Z}.\label{glunits}
\end{align}
The first follows from the units of a polynomial Laurent polynomial ring over a domain, locally on $Z$ and then by gluing. The second follows by localisation on $\A^5_Z$ along the two prime divisors $\det=0$ and $s=0$; each is principal of multiplicity one. The determinant divisor is irreducible, as is seen on geometric fibres by the rank-at-most-one matrix parametrisation, and has generic multiplicity one. Equivalently, one can check both formulas on affine opens and use uniqueness of the exponents. These facts avoid any general unit theorem for products over an arbitrary base.

\begin{lemma}\label{lin}
Suppose $Z$ is a regular integral noetherian $S$-scheme with $\Pic(S)\xrightarrow{\sim}\Pic(Z)$ and $\Gamma(Z,\OX^\times)=R^\times g^{\Z}$, where $g$ is a semi-invariant for $G=\Aff$ or $G=\GL_2\times\Gm$. Then
\[
 \Pic([Z/G])\simeq\Pic(S)\oplus\bigl(X^*(G)/\langle\operatorname{wt}(g)\rangle\bigr),
\]
where $X^*(G)$ denotes the group of relative characters $G\to\Gm$ and $\operatorname{wt}(g)$ is defined by $g(hz)=\operatorname{wt}(g)(h)g(z)$.
\end{lemma}
\begin{proof}
A line bundle on the quotient is a $G$-linearised line bundle on $Z$. Its underlying bundle is pulled back from a unique class on $S$, and such a pullback has a canonical linearisation. Tensoring by its inverse reduces to a linearisation on the trivial line. This is given, in the convention of a multiplier from the fibre at $z$ to that at $hz$, by a unit $\phi(h,z)$ satisfying the cocycle identity and $\phi(1,z)=1$. Equations~\eqref{affunits}--\eqref{glunits} show that $\phi=u(z)\chi(h)$, with $\chi$ a power of $a$ or a product of powers of $\det$ and $s$. Normalisation gives $u=1$. Conversely, each such character defines a linearisation. Two characters differ by an isomorphism if and only if their ratio is the weight of a unit on $Z$. The units pulled back from $S$ have weight zero. This proves the claimed split description.
\end{proof}

For $G=\Aff$, the character group is $\Z$ generated by $a$. By Lemmas~\ref{slice}, \ref{vand} and \ref{lin},
\[
 \Pic(\X_n)=\Pic(S)\oplus\Z/(m(m-1)/e).
\]
In the coordinate $u=1/x$ at infinity, the action is $u\mapsto u/(a+bu)$, so the distinguished tangent multiplier is $a^{-1}$. Thus $[L_n]$ is minus the class of $a$, and generates the cyclic summand. The product of the $m$ finite tangent lines has weight $m$ (permutations of tensor factors have no signs). Hence
\begin{equation}\label{Lweight}
 [p^*L]=-(n-2)[L_n].
\end{equation}
The order of $p^*L$ is $N/\gcd(N,n-2)$, equal to the three cases in Theorem~\ref{main}. This calculation already proves the distinguished-point half of that theorem.

The sign bundle on $\X_n$ is associated to the character $\operatorname{sgn}:\Sn_m\to\Gm$ via the ordering torsor. On $[V_m/(\Aff\times\Sn_m)]$, the unit $D_m$ has character $a^{q_m}\operatorname{sgn}$. Hence the sign class is $q_m[L_n]$. For $e=1$, this is the unique nonzero element of order two in the cyclic summand; for $e=2$, it is zero. This proves Corollary~\ref{sign} for $\X_n$.

\section{The fully unordered quotient}\label{sec:unordered}
Let $B_n=\A^{n+1}_S$ be the affine space of binary forms of degree $n$ and $B_n^{\rm sm}$ its open of forms with distinct geometric roots. We use $G=\GL_2\times\Gm$ acting by
\[
 (A,s)F(v)=sF(A^{-1}v),\qquad
 C=\{(tI_2,t^n):t\in\Gm\}\subset G.
\]
The subgroup $C$ acts trivially on $B_n$. Quotienting first by the scalar $s$ gives the projective open $W_n\subset\PP^n_S$ of squarefree binary forms up to scale. This is the space of effective Cartier divisors of degree $n$ in $\PP^1_S$ finite \'etale over the base. Indeed the symmetric power of the projective line is the projective space of binary forms, and the distinct-root open is the quotient of $F_n(\PP^1_S)$ by its ordering torsor. Hence
\begin{equation}\label{unordslice}
 \Y_n\simeq[W_n/\PGL_2].
\end{equation}
A $G$-linearised bundle on $B_n^{\rm sm}$ descends to this stack precisely when the group scheme $C$ acts trivially on the bundle. To see this, descend first along the free scalar $\Gm$-torsor $B_n^{\rm sm}\to W_n$. Since the two factors of $G$ commute, effective descent gives a $\GL_2$-linearised bundle on $W_n$. A central scalar $tI_2$ takes $F$ to $t^{-n}F$; returning to the same representative by the scalar action $t^n$ gives exactly the action of $(tI_2,t^n)\in C$. Hence the central $\Gm$ acts trivially on the descended bundle if and only if $C$ acts trivially on the original bundle, as identities of morphisms. In that case the linearisation is constant along the fibres of the fppf torsor $\GL_2\to\PGL_2$ and descends to a $\PGL_2$-linearisation, whose cocycle identity follows by faithful flatness. Conversely any such linearisation pulls back with trivial $C$-action. This argument uses group schemes, not just geometric points.

\begin{lemma}\label{binary}
The reduced discriminant divisor in $B_n$ is principal, with an equation $h_n$ such that $\disc(F)=h_n^e$. The equation is homogeneous of degree $2(n-1)/e$ and has $G$-character
\begin{equation}\label{hweight}
 \operatorname{wt}(h_n)=\det^{-n(n-1)/e}s^{2(n-1)/e}.
\end{equation}
Moreover $\Pic(B_n^{\rm sm})\simeq\Pic(S)$ and $\Gamma(B_n^{\rm sm},\OX^\times)=R^\times h_n^{\Z}$.
\end{lemma}
\begin{proof}
Write $F(X,Y)=\sum_{j=0}^n b_j X^{n-j}Y^j$. The universal binary discriminant is the homogeneous polynomial of degree $2(n-1)$ which on $b_0\ne0$ equals $b_0^{2(n-1)}\disc(f)$, where $f(x)=F(x,1)/b_0$. When $e=1$ set $h_n=\disc(F)$. When $e=2$, this identity and Lemma~\ref{vand} show that $\disc(F)$ is a square in the localisation of $\mathbb F_2[b_0,\ldots,b_n]$ at $b_0$. Its square root belongs to the polynomial ring itself, since the latter is integrally closed and the root is integral over it. It is homogeneous of degree $n-1$; base change defines $h_n$ over $S$.

Over $K$, Lemma~\ref{vand} proves irreducibility on the chart $b_0\ne0$, apart from the invertible factor in $b_0$. There is no extra factor $b_0$, because a binary form with a simple root at infinity and $n-1$ distinct finite roots has nonzero discriminant over an algebraic closure. This proves irreducibility of $h_n$ over $K$. As in Lemma~\ref{vand}, no vertical codimension-one component is possible, since every geometric fibre contains squarefree forms. The repeated-root locus itself is irreducible: it is the image on underlying points of the map from the affine spaces of linear and degree-$n-2$ forms sending $(\ell,H)$ to $\ell^2H$, using geometric points (including the zero form). Thus $\divi(h_n)$ is the reduced discriminant divisor on the total space. The Picard and unit assertions follow by localisation.

The universal discriminant transforms by $\det(A)^{-n(n-1)}s^{2(n-1)}$, as follows by factoring into linear forms and taking the product of the squared pairwise brackets. If $e=2$, its square root has the character in \eqref{hweight}: squaring both sides of the transformation identity gives equality, and Frobenius is injective on the integral coordinate rings (or on their generic fields). The case $e=1$ is immediate. The transformation identity therefore holds over the whole base.
\end{proof}

\begin{proof}[Proof of Theorem~\ref{main} for $\Y_n$]
By Lemmas~\ref{lin} and \ref{binary}, linearisations on $B_n^{\rm sm}$ are classified, after removing a base pullback, by characters $\det^u s^v$ modulo the discriminant relation. Triviality on $C$ is exactly $2u+nv=0$. The relation \eqref{hweight} belongs to this lattice. The lattice is infinite cyclic with primitive generator
\[
 j(A,s)=\det(A)^{-n/d}s^{2/d}.
\]
It descends by \eqref{unordslice} to a line bundle $J_n$ on $\Y_n$. The reduced discriminant has character $j^{(n-1)d/e}=j^M$. We obtain $\Pic(\Y_n)=\Pic(S)\oplus\Z/M$, with generator $J_n$.

To calculate $p^*$, use the affine slice with last point at infinity. The monic polynomial $f$ of degree $m$ gives the binary form
\[
 F(X,Y)=Y\prod_{i=1}^{m}(X-r_iY).
\]
For $(a,b)\in\Aff$, put $A=\left(\begin{smallmatrix}a&b\\0&1\end{smallmatrix}\right)$ and $s=a^m$. Then $(A,s)$ sends this normalised form to the form with finite roots $ar_i+b$, preserving its coefficient normalisation. Thus the pullback of $j$ is the affine character
\[
 a^{-n/d}a^{2m/d}=a^{(n-2)/d}.
\]
It has class $-(n-2)[L_n]/d$, where the notation means the integral multiple $-((n-2)/d)[L_n]$. Since $N=M(n-2)/d$, the map of cyclic summands is injective. It is the identity on the base summands, so $p^*$ is injective on the whole group. By \eqref{Lweight}, $p^*[L]=p^*(dJ_n)$, proving $[L]=dJ_n$. Its order is the order previously computed for $p^*L$. This completes the proof.
\end{proof}

The sign line on $\Y_n$ pulls back to the sign line on $\X_n$, because the restriction of the sign character of $\Sn_n$ to $\Sn_{n-1}$ is the sign character. It has order at most two and is trivial in characteristic two. In the other case its pullback is nontrivial, by the marked calculation. To check its base component, note that the sign line becomes trivial on the ordered atlas $M_{0,n,S}$. Normalising three labelled points to $0,1,\infty$ identifies this atlas with the complement of the diagonals and the coordinate hyperplanes $z_i=0,1$ in $\A^{n-3}_S$. These are principal prime divisors, so localisation gives $\Pic(M_{0,n,S})\simeq\Pic(S)$ by pullback. The character generator $J_n$ is trivial on the ordered atlas: indeed its pullback factors through $\X_n$, where it is a power of $L_n$; the normalisation of three points trivialises the universal projective line and the tangent at each labelled point (a finite point has the affine tangent frame, and the point at infinity the reciprocal-coordinate frame). Thus the sign line has zero base component, including when $\Pic(S)$ contains $2$-torsion. Equivalently, this follows from the explicit block-diagonal formula for $p^*$ and the sign computation on $\X_n$. It equals $(M/2)J_n$ when $e=1$. This finishes the proof of Corollary~\ref{sign}.

In particular, for a regular integral base of mixed characteristic and a point with residue field $k$ of characteristic two, the restriction of either cyclic summand to the corresponding stack over $k$ is surjective, with kernel generated by the sign class. Indeed the generators are defined by characters over the base, and the orders on the fibre are exactly half the orders on the total space. The base summands restrict trivially to $k$.

\begin{remark}[Explicit trivialisations of the product tangent line]
There is a direct check of the upper bounds for $L$, extending the bracket construction in \cite{HuaTan}. On the ordered configuration space in $\PP(V)$, $V=\OX_S^2$, let $\ell_i$ be the tautological line over the $i$th point. The tangent line is $\ell_i^{-2}\otimes\det V$. The product of pairwise brackets $\prod_{i<j}(v_i\wedge v_j)$ is a nowhere-vanishing section of
\[
 \bigotimes_i\ell_i^{-(n-1)}\otimes(\det V)^{\binom n2}.
\]
It is $\GL_2$-equivariant and transforms under permutations by sign. Its square is a symmetric trivialising section of $L^{\otimes(n-1)}$. If $n$ is odd and $e=2$, the product itself is a symmetric trivialising section of $L^{\otimes(n-1)/2}$. These descend to $\Y_n$. The lower bounds are supplied by the distinguished-point calculation, independently of the binary-form character computation.
\end{remark}

\section{Grothendieck's table and low-degree checks}\label{sec:checks}
For a base with $\Pic(S)=0$, Theorem~\ref{main} gives Table~\ref{tab:groth}. The historical entries are as transcribed in \cite{HuaReg,HuaTan}; the characteristic columns give the actual orders, with $L$ on the fully unordered quotient and $L_n$ on the marked quotient. The unqueried four-point entries are correct when $e=1$, and only the queried value $12$ for $L_5$ is correct among the other four entries in that characteristic.
\begin{table}[ht]
\centering
\begin{tabular}{c cc cc cc}
\toprule
 &\multicolumn{2}{c}{Folder 146, p.~70}&\multicolumn{2}{c}{$e=1$}&\multicolumn{2}{c}{$e=2$}\\
$n$&$L$&$L_n$&$L$&$L_n$&$L$&$L_n$\\\midrule
4&3&6&3&6&3&3\\
5&$12\,?$&$12\,?$&4&12&2&6\\
6&$20\,?$&$60\,?$&5&20&5&10\\\bottomrule
\end{tabular}
\caption{The tangent-line orders in the table from the Montpellier archive.}\label{tab:groth}
\end{table}
For $n=3$, $M_{0,3,S}=S$ and the two quotient stacks are $B_S\Sn_2$ and $B_S\Sn_3$. Both groups have abelianisation $\Z/2$, giving the expected relative Picard group $\Hom(\Z/2,R^\times)$, of order two for $e=1$ and trivial for $e=2$.

\subsection{The anharmonic group at four points}
The following independent calculation retains the direct link to folder 140-1. Let $U=\PP^1_S\setminus\{0,1,\infty\}$ and $\Sigma=\Sn_3$ acting by the six anharmonic substitutions. With the cross-ratio obtained by normalising the first three points, the tangent line at the remaining point is $T_{U/S}$. Put $Q=\ker(\deg:\Z\{0,1,\infty\}\to\Z)$. The divisor localisation sequence gives $\Pic(U)=\Pic(S)$ and the exact sequence of $\Sigma$-modules
\begin{equation}\label{useq}
 1\longrightarrow R^\times\longrightarrow\Gamma(U,\OX^\times)\xrightarrow{\divi}Q\longrightarrow0.
\end{equation}
The equivariance is the natural action on the three boundary sections. As base pullbacks have canonical linearisations, descent gives
\[
 \Pic([U/\Sigma])\simeq\Pic(S)\oplus H^1(\Sigma,\Gamma(U,\OX^\times)).
\]
Indeed one can first remove the underlying base bundle, then compute the linearisations of the trivial bundle by cocycles, modulo coboundaries.

The degree-zero permutation lattice has $Q^\Sigma=0$. Shapiro's lemma gives
\[
 H^1(\Sigma,\Z^3)=H^1(\Sn_2,\Z)=0.
\]
The degree map on invariants is multiplication by three. Consequently $H^1(\Sigma,Q)=\Z/3$. Also $H^1(\Sigma,R^\times)=\mu_2(R)$, since the action is trivial. The long exact sequence of \eqref{useq} bounds the order of the relative Picard group by $3|\mu_2(R)|$.

With $\lambda$ the cross-ratio coordinate, use the action $(\sigma\cdot u)(\lambda)=u(\sigma^{-1}\lambda)$ on functions. In the tangent frame $\partial/\partial\lambda$, the cocycle is the pushforward multiplier
\[
 J_\sigma(\lambda)=\sigma'(\sigma^{-1}\lambda)=\frac{1}{(\sigma^{-1})'(\lambda)}.
\]
The chain rule gives $J_{\sigma\tau}=J_\sigma(\sigma\cdot J_\tau)$. For the three-cycle $\sigma(\lambda)=1/(1-\lambda)$, one has $J_\sigma=\lambda^2$ and $\divi(J_\sigma)=(2,0,-2)$, in coordinates indexed by $0,1,\infty$. If this were $\sigma v-v$ for $v\in Q$, the action $\sigma(v_0,v_1,v_\infty)=(v_\infty,v_0,v_1)$ would force $v_0=v_1$, $v_\infty-v_0=2$, and $3v_0=-2$, impossible. Thus the image of the tangent class in $H^1(\Sigma,Q)$ has order three. For the transposition $\beta(\lambda)=1-\lambda$, $J_\beta=-1$. A coboundary on $\langle\beta\rangle$, evaluated at $\beta$, has the form $(\lambda/(1-\lambda))^k$ for an integer $k$ and is constant only when it equals one. Therefore the restriction of the tangent class is nontrivial when $e=1$. It follows from the upper bound that the relative group is generated by the tangent class and has order six for $e=1$, three for $e=2$. This proves the assertion recorded in folder 140-1 with the tangent generator identified.

\subsection{The quartic at five points}
For $n=5$, put $f=x^4+c_1x^3+c_2x^2+c_3x+c_4$. In characteristic two,
\[
 f'=c_1x^2+c_3,\qquad
 \disc(f)=(c_1^2c_4+c_1c_2c_3+c_3^2)^2.
\]
The formula follows by taking the resultant with $f'$; alternatively one may reduce $f$ modulo $c_1x^2+c_3$ over the generic field. The reduced equation is primitive and linear in $c_4$, with coprime leading and constant coefficients in the polynomial ring over the prime field. Its three terms have weights $2+4$, $1+2+3$ and $2\cdot3$, all equal to six. It is translation invariant by the Vandermonde identity. Thus the marked relative group is $\Z/6$, and the product tangent class has weight three and order two. The unordered relative group is $\Z/2$, and its generator pulls back to the unique order-two element of the marked group. In characteristic different from two the corresponding groups are $\Z/12$ and $\Z/4$.

\section{Complex topology and the character group}\label{sec:top}
Let $S=\operatorname{Spec}\C$. Denote by $\Gamma_n^\bullet$ the orientation-preserving mapping class group of the $n$-punctured sphere with the last puncture distinguished, and by $\Gamma_n$ the group in which all punctures may be permuted. The complex orbifold fundamental groups of $\X_n$ and $\Y_n$ are $\Gamma_n^\bullet$ and $\Gamma_n$ respectively, with orbifold understood in the stack sense (including ineffective stabilisers). Indeed the analytic quotient presentations above identify their homotopy types with the homotopy quotients of unordered configurations in $\C$ and $\PP^1(\C)$ by $\Aff(\C)$ and $\PGL_2(\C)$, respectively. In the first case the affine group is connected and its fundamental group is generated by a full rotation of the affine plane; in the second, the fundamental group of $\PGL_2(\C)$ is generated by a full rotation of the sphere. The homotopy sequences of the two quotients therefore impose exactly the full-twist relations on the ordinary and spherical braid groups, respectively. These are the standard mapping class group presentations \cite{BB,FM}. In the marked case,
\[
 \Gamma_n^\bullet\simeq B_{n-1}/\langle\Delta^2\rangle,
\]
where $B_{n-1}$ is the braid group and $\Delta^2$ is the full twist. Its abelianisation is $\Z/((n-1)(n-2))$ because each standard braid generator has exponent one and the full twist has exponent $(n-1)(n-2)$. Here the full twist, rather than the whole centre, is the correct kernel also for $n=3$, when $B_2\simeq\Z$. In the unordered case the sphere braid relation has exponent $2(n-1)$ and the full twist exponent $n(n-1)$, giving $\Z/((n-1)\gcd(2,n))$; see \cite{BB,FM}. These numbers are not new, and are explicitly recalled in \cite{HuaTan}.

\begin{proposition}\label{Kummer}
There are natural isomorphisms
\begin{align*}
 \Pic(\X_n)&\simeq\Hom((\Gamma_n^\bullet)^{\rm ab},\C^\times),\\
 \Pic(\Y_n)&\simeq\Hom(\Gamma_n^{\rm ab},\C^\times).
\end{align*}
They are compatible with pullback along $p$ and restriction of characters.
\end{proposition}
\begin{proof}
For either stack $\mathcal Z$, Theorem~\ref{main} gives an exponent $r$ for its Picard group ($N$ or $M$). Its global units are constant: in the affine presentations they are exactly the weight-zero units, and the nonconstant discriminant unit has nonzero character. The Kummer sequence on the \'etale site gives
\[
 \C^\times/(\C^\times)^r\longrightarrow H^1_{\rm et}(\mathcal Z,\mu_r)\longrightarrow\Pic(\mathcal Z)[r]\longrightarrow0.
\]
The first term vanishes. For clarity, put $P=M_{0,n,\C}$ and let $H=\Sn_{n-1}$ or $\Sn_n$, so $\mathcal Z=[P/H]$. A $\mu_r$-torsor on $\mathcal Z$ is, by effective \'etale descent along the atlas $P\to[P/H]$, a finite \'etale $\mu_r$-torsor on $P$ together with an $H$-equivariant structure commuting with the $\mu_r$-action. The descent isomorphisms are on $P\times H$, and their cocycle identity is on $P\times H\times H$. The scheme Riemann existence theorem identifies finite \'etale covers of each of these complex varieties with finite topological covers of their analytifications, fully faithfully and compatibly with pullback. It therefore identifies the torsors, their equivariant structures and their cocycle identities with the corresponding analytic data. In particular $H^1_{\rm et}(\mathcal Z,\mu_r)$ is the group of principal $\mu_r(\C)$-covers of the quotient orbifold, or equivalently $\Hom(\pi_1^{\rm orb}(\mathcal Z),\mu_r(\C))$. Since the abelianisations just computed have exponent $r$, the characters into $\mu_r(\C)$ are all characters into $\C^\times$. For compatibility with $p$, one can use the common exponent $N$ (since $M$ divides $N$), and restrict the equivariant structure from $\Sn_n$ to $\Sn_{n-1}$. The Kummer isomorphisms commute with pullback, so the resulting character map is precisely restriction.
\end{proof}

In particular, at $n=4$, $\Gamma_4^\bullet\simeq B_3/\langle\Delta^2\rangle\simeq PSL_2(\Z)\simeq C_2*C_3$. The algebraic Picard group is its character group, not canonically its abelianisation. Its order-two character is the sign character, since the permutation map sends a standard braid generator to a transposition. In characteristic two the corresponding algebraic sign line is trivial. This is a statement about line bundles, not a disappearance of a free-product factor of the complex mapping class group.

\subsection{The Teichm\"uller tower and the cyclotomic character}
Grothendieck's reconstruction principle \cite{Esq} singles out the first two modular dimensions, represented in genus zero by $M_{0,4}$ and $M_{0,5}$. In a recent development, Lochak, Nakamura and Schneps \cite[Theorem~1.1]{LNS} establish an action of $\widehat{GT}$ on the full profinite completions of the genus-$g$ mapping class groups with zero or one marked point for every $g\geq1$. Our two genus-zero configuration quotients distinguish one puncture or allow all punctures to be permuted; this is a related distinction, not an identification with the two higher-genus groups of their theorem.

There is a direct connection at the level of abelianisation. For $n\geq4$, Drinfeld's action on $\widehat B_{n-1}$, recalled in \cite[Theorem~2.1]{LNS}, sends each standard braid generator to a conjugate of its $\lambda$-th power, where $(\lambda,f)\in\widehat{GT}$ and $\lambda\in\widehat{\Z}^{\times}$. It also sends the full twist to its $\lambda$-th power. It therefore descends to the profinite completion of $\Gamma_n^\bullet$ and acts on its abelianisation $\Z/((n-1)(n-2))$ by multiplication by $\lambda$. Via Proposition~\ref{Kummer}, precomposition with this automorphism sends a character $\chi$ to $\chi^\lambda$, with the exponent interpreted modulo its order. In particular it fixes the sign character and induces an automorphism on the quotient by that order-two character. The latter quotient has precisely the order of the relative Picard group in characteristic two by Theorem~\ref{main}. This is a comparison of finite character groups; it does not construct an action on a characteristic-two moduli stack or on the full algebraic Teichm\"uller tower.

\section{The three-primary class on a holonomy torus}\label{sec:hol}
The four-point calculation admits a further cohomological interpretation, relevant to the symmetry-fixed holonomies in \cite{Pla}. Let $\Lambda$ be a lattice and $A$ a finite-order automorphism of it without eigenvalue one. Put $T=(\Lambda\otimes\mathbb R)/\Lambda$. The long exact sequence of
\[
 0\longrightarrow\Lambda\longrightarrow\Lambda\otimes\mathbb R\longrightarrow T\longrightarrow0
\]
identifies $T^{\langle A\rangle}$ with $H^1(\langle A\rangle,\Lambda)$, since the invariant real vector space vanishes and its first group cohomology vanishes by averaging. The cyclic group cohomology formula gives
\begin{equation}\label{torus}
 T^{\langle A\rangle}\simeq\Lambda/(A-I)\Lambda,
 \qquad |T^{\langle A\rangle}|=|\det(I-A)|.
\end{equation}
For the square and hexagonal lattices, rotations of orders four and three have fixed groups of orders two and three respectively. More generally the counts for nonidentity finite-order elements in $SL_2(\Z)$ are $4,3,2,1$ at orders $2,3,4,6$.

\begin{proposition}\label{holes}
With $Q$ the degree-zero permutation lattice of the four-point calculation and $C_3\subset\Sigma$ the cyclic subgroup of order three, there are isomorphisms
\[
 H^1(\Sigma,Q)\xrightarrow{\sim}H^1(C_3,Q)\xleftarrow{\sim}((Q\otimes_{\Z}\mathbb R)/Q)^{C_3}.
\]
The last fixed group consists of the origin and the two deep-hole classes of the hexagonal lattice. The relative Picard group's three-primary subgroup maps isomorphically to this group in either characteristic.
\end{proposition}
\begin{proof}
The restriction map is injective by inflation--restriction, since $Q^{C_3}=0$. Its source has order three by the computation in Section~\ref{sec:checks}. Its target has order three by \eqref{torus}, since the three-cycle acts on the rank-two lattice $Q$ with characteristic polynomial $t^2+t+1$. Thus it is an isomorphism. The connecting homomorphism in the lattice sequence identifies the fixed torus with the latter cohomology group. Equipped with the Euclidean metric from $\Z^3$, $Q$ is the root lattice $A_2$, a hexagonal lattice. In the basis $\alpha=(1,-1,0)$ and $\beta=(0,1,-1)$ the three-cycle sends $\alpha$ to $\beta$ and $\beta$ to $-\alpha-\beta$. Its fixed classes are represented by $0$, $(\alpha+2\beta)/3$ and $(2\alpha+\beta)/3$. These are, modulo $Q$, the origin and the centres of the two types of equilateral Delaunay triangles of the lattice, i.e. its two deep-hole classes \cite{CS}. Finally the tangent calculation shows that the map from the relative Picard group to $H^1(\Sigma,Q)$ is surjective, with kernel $\mu_2(R)$. Its restriction to the three-primary subgroup is therefore an isomorphism.
\end{proof}

The square lattice fixed subgroup of order two has the same abstract group as the sign contribution in characteristic different from two, but the above argument supplies no analogous lattice comparison map for it. The hexagonal identification is more precise: it arises from restriction and the connecting homomorphism on the very permutation lattice occurring in the divisor sequence. The two groups are relevant to the holonomy fixed points studied in \cite{Pla}. This result does not identify a moduli stack with a photonic system, or produce a physical realisation of the higher configuration levels.

\section*{Acknowledgements}
The author thanks Michel Hua for his modernised readings of the Montpellier papers and for the correspondence that prompted this work.

\section*{Use of AI-assisted tools}
The original draft was developed with Anthropic Claude Opus 5; OpenAI ChatGPT (GPT-6.2) was used for an adversarial mathematical review and for developing and drafting the extended results. The extended manuscript was subsequently subjected to two further AI-assisted mathematical and bibliographical checks using Claude Opus. The author takes responsibility for the content of the manuscript.

\end{document}